\documentclass[12pt,a4paper]{article}
\usepackage[utf8]{inputenc}
\usepackage[T1]{fontenc}
\usepackage{fixltx2e}
\usepackage{graphicx}
\usepackage{longtable}
\usepackage{float}
\usepackage{wrapfig}
\usepackage{soul}
\usepackage{textcomp}
\usepackage{marvosym}
\usepackage[nointegrals]{wasysym}
\usepackage{latexsym}
\usepackage{amssymb}
\usepackage{hyperref}
\usepackage{amsmath}
\usepackage{amsthm}
\usepackage{master}
\usepackage{pxfonts}
\usepackage{eucal}
\newtheorem{dfn}{Definition}[section]
\newtheorem{thm}[dfn]{Theorem}
\newtheorem{lem}[dfn]{Lemma}
\newtheorem{cor}[dfn]{Corollary}
  
\usepackage{xcolor}
\newif\ifreview
\reviewfalse
\ifreview
  \newcommand{\chg}[1]{\textcolor{red}{#1}}
  \newcommand{\deltext}[1]{{\color{red}\setbox0\hbox{#1}\rlap{\rule[0.55ex]{\wd0}{0.5pt}}\box0}}
  \newenvironment{chgblock}{\color{red}}{}
\else
  \newcommand{\chg}[1]{#1}
  \newcommand{\deltext}[1]{}
  \newenvironment{chgblock}{}{}
\fi
\newtheorem{prop}[dfn]{Proposition}
\theoremstyle{remark}
\newtheorem*{rem*}{Remark}
\theoremstyle{plain}

\title{Bayes Prior Selection by Alpha Divergence\thanks{\chg{Master's thesis, Kyoto University, 2013. This version, prepared in 2026 from the final source of 1 February 2013, corrects typographical errors, makes minor additions, and adds Section~7.}}}
\author{Kotaro Kamiya \thanks{Department of Mathematics, Kyoto University}}
\date{2013/1/15}
\hypersetup{
  pdfkeywords={},
  pdfsubject={},
  pdfcreator={Emacs Org-mode version 7.8.11}}

\begin{document}

\maketitle

    \ifreview
    {\sloppy\color{red}\noindent\textbf{Review copy.} Insertions and replacements are red and deletions are struck through. The submission version prints the corrected text plainly.}
    \fi

    \begin{abstract}
      In this paper, we consider \chg{the} Bayes prior selection problem.
      To determine \chg{the} Bayesian predictive density, we define a risk function
      by using \chg{the} alpha divergence from a true density to a predictive density.
      We prove that, in the context of statistical decision theory,
      \chg{the} family of Bayes rules is essentially complete \chg{in the} family of predictive rules under the risk function.
    \end{abstract}
\newpage
\section{Introduction}
\label{sec-1}

    One of the main \chg{tasks} in statistics is making \chg{a} predictive density from data in order to infer a true density.
    In standard statistics, we first set the statistical model\chg{,} which is a parametrized family of probability densities\chg{,}
    and second estimate the parameter to get the predictive density.
    A typical example is \deltext{the} maximum likelihood estimation. \\

    In Bayesian statistics, we assume that the parameter is a random variable
    and set a distribution on it\chg{,} which is said to be a prior distribution.
    We obtain predictive densities from the prior distribution.
    Therefore, which prior distribution we should choose, called \chg{the} prior selection problem, is an important problem.
    Our purpose is \chg{to give} an answer to the prior selection problem. \\

    We use the framework of statistical decision theory and the concept of information geometry.
    In concrete terms, we define the risk function by using \chg{the} $\alp$-divergence $D_{\alp}$
    from \chg{the} true \deltext{the} density to a prediction density as a loss function\chg{,}
    because \chg{a} divergence, introduced in information geometry, represents a distance between two densities. \\

    Our main result is as follows.
    We can find the best prior distribution whose Bayesian predictive density is superior
    \chg{to} any other prediction \chg{density} in the sense of the risk function.
    To be more precise, we show that \chg{the} family of Bayes rules
    which map observed data to Bayesian predictive densities
    is essentially complete under the risk function when $\alp \in (0,1)$.    
    The case of $\alp=1$ is discussed by F. Komaki \cite{komaki2011bayesian}. \\

    The plan of this paper is as follows.
    In \chg{Sections} 2, 3 and 4, we introduce some theories related to statistics for the preparation of the result.
    These are information geometry (Section 2) \cite{amari2007methods},
    statistical decision theory (Section 3) \cite{ferguson1967mathematical}
    and Bayesian statistics (Section 4) \cite{billingsley1971weak} \cite{zhu1998information}.
    In \chg{Section} 5, we present our result.
    In \chg{Section} 6, we give the proof of the result. \chg{Section~7 discusses the result.}

    \subsubsection*{Acknowledgments} 
    The author is deeply grateful to Assoc.\ \chg{Prof.}\ Takashi Okaji\chg{,} whose comments and suggestions were \chg{invaluable} throughout the course of his study.
    He would also like to express his gratitude to his friends and his family for their moral support and warm \chg{encouragement}. 

  \newpage
\section{Information Geometry}
\label{sec-2}

    In this section, we define some families of (probability) densities
    and \chg{the} $\alp$-divergence\chg{,} which represents a distance between two densities. \\
    
    Let $\X = \{ x_0, x_1, \dots , x_n \}$, $\Pti$ a family of positive densities on $\X$, namely,
    $$\Pti = \set{ p : \X \to \R }{ \forall x \in \mathcal{X}.\ p(x) > 0,\ \sumx p(x) < \infty } $$
    and $\P$ a family of positive probability densities on $\X$, namely,
    $$\P = \set{ p : \mathcal{X} \to \mathbb{R} }{ \forall x \in \mathcal{X}.\ p(x) > 0,\ \sumx p(x) = 1 }. $$
    The element in $\Pti$ is said to be a density and one in $\P$ a probability density.
    Considering $\Pti$ is a natural way in information geometry and is necessary since \chg{the} Bayesian predictive density,
    defined in \chg{Section} 4, is not normalized. \\
    
    We can parameterize $p(x) \in \P$ as
    \begin{align*}
      p(x_i;\xi) := \begin{cases}
        \xi^i & i= 1, \dots, n \\
        1 - \sum_{i=1}^{n} \xi^i & i= 0
      \end{cases}
    \end{align*}
    where $\xi$ belongs to
    \[ \Xi = \set{ (\xi^1, \dots , \xi^n) \in \mathbb{R}^n }{ \forall i \in \{1, \dots, n\}.\ \xi^i > 0, \sum_{i = 1}^n \xi^i < 1 }\chg{,} \]
    which is said to be \chg{the} parameter space of $\P$. Given $\Xi$, we write $p(x)$ as $p(x;\xi)$ or $p_{\xi}$
    and assume that the mapping $\xi \mapsto p(x;\xi)$ is continuous for each $x \in \X$. \\
    
    The aim of \deltext{the} statistical estimation is to find the parameter of
    the true density which generates observed data. 
    For this, we set the statistical model $\Pth$ which may include the true density.
    We also assume that the parameter space of $\Pth$ is compact, that is,
    $$ \Pth = \set{\pxt \in \P}{\theta \in \Theta,\ \Theta\ \textrm{is a \chg{nonempty} compact subset of}\ \Xi}. $$
         
    Let us introduce the $\alp$-divergence $D_{\alp}$\chg{,}
    which is a distance-like measure of the \chg{separation} between two densities.
    We use $D_{\alp}$ as a loss function to determine which density is the
    nearest to the true density.
    
    \begin{dfn}[Alpha Divergence]
      Let $\alp \in [0,1]$ and $p,q \in \Pti $.
      The mapping $D_{\alp}: \Pti \times \Pti \to \R $ defined below is said to be \chg{the} $\alp$-divergence from $p$ to $q$.
      \begin{align*}
      & \Dpq := \frac{1}{\alp (1-\alp)} \sumx (\alp p(x) + (1-\alp) q(x) - \pwd{p(x)} \pwm{q(x)})\quad \textrm{for}\ \alp \in (0,1), \\
      & D_0 (p \| q) = D_1 (q \| p) := \sumx (p(x) - q(x) + q(x) \log \frac{q(x)}{p(x)}). 
      \end{align*}   
    \end{dfn}
    \begin{chgblock}
    \begin{rem*}
      The parameter $\alp$ here is the $\delta$ of Zhu and Rohwer \cite{zhu1998information,ZR95}. In Amari's parametrization \cite{amari2007methods} the same divergence is the $\alpha_{\mathrm A}$-divergence with $\alpha_{\mathrm A}=1-2\alp$, so that $\alp\in(0,1)$ corresponds to $\alpha_{\mathrm A}\in(-1,1)$ and $\alp=1$ to the Kullback--Leibler divergence. The parametrization used here is that of Cichocki and Amari \cite[Eq.~(4)]{CA10}.
    \end{rem*}
    \end{chgblock}
    Throughout this paper, we consider the case of $\alp \in (0,1)$.
    \chg{The} $\alp$-divergence is \chg{neither} symmetric nor does \chg{it} satisfy the triangle inequality.
    However, it possesses \chg{a} useful property.
    \begin{thm}[Cosine Theorem, \cite{zhu1998information}, Theorem 4.1] If $p, q, r \in \Pti$, then
      $$ \Dpq = \Dpr + \Drq - \frac{1}{\alp (1-\alp)} \sumx (\pwd{p(x)} - \pwd{r(x)})(\pwm{q(x)} - \pwm{r(x)}). $$
    \end{thm}
    \begin{proof}
      \begin{align*}
        \Dpq - \Dpr &= \frac{1}{\alp (1-\alp)} \sumx \Biggl[ \biggl\{ \alp p(x) + (1-\alp) q(x) - \pwd{p(x)} \pwm{q(x)} \biggr\} \\
        & \qquad \qquad \qquad \qquad - \biggl\{ \alp p(x) + (1-\alp) r(x) - \pwd{p(x)} \pwm{r(x)} \biggr\} \Biggr]\\
        &= \frac{1}{\alp (1-\alp)} \sumx \biggl\{(1-\alp)  q(x) - (1-\alp) r(x) - \pwd{p(x)} \pwm{q(x)} + \pwd{p(x)} \pwm{r(x)} \biggr\} \\
        &= \frac{1}{\alp (1-\alp)} \sumx \biggl\{\alp r(x) + (1-\alp) q(x) - \pwd{r(x)} \pwm{q(x)} \\
        & \qquad \qquad \qquad \qquad - (\pwd{p(x)} \pwm{q(x)} - \pwd{p(x)} \pwm{r(x)} - \pwd{r(x)} \pwm{q(x)} + r(x)) \biggr\} \\
        &= \Drq - \frac{1}{\alp (1-\alp)} \sumx (\pwd{p(x)} - \pwd{r(x)})(\pwm{q(x)} - \pwm{r(x)}). \qedhere
      \end{align*}
    \end{proof}   
         
\section{Statistical Decision Theory}
\label{sec-3}

     In this section, we introduce a risk function and admissible densities.
     Admissibility is a guide to decide which density we should select. \\

     Let $\X$ be a discrete and finite set, $\Pti$ a family of positive densities on $\X$,
     $\P$ a family of positive \chg{probability} densities on $\X$, $\Theta$ \chg{the} parameter space of \chg{$\Pth$}
     and $z = (z_{1}, \dots, z_{N}) \in \X^{N}$ independent observations, namely,
     $\{z_{t}\}_{t=1}^{N}$ are N independent random variables distributed according to $\pxt \in \Pth$. \\

     We would like to infer the true density which may be in $\Pth$ by using observed data.
     A mapping $\tau : \X^{N} \to \Pti$ is said to be a predictive rule.
     Given observed data $z \in \X^{N}$, the image $\tau(z) \in \Pti$ represents a predictive density
     and is also written as $\tau(x;z)$ or just $\tau$.
     We denote a family of predictive rules by $\Delta$. \\

     Let us introduce a risk function and an ordering of predictive \chg{rules}.
     They are the guides \chg{for the} selection of predictive rules.
     We select the point which optimizes the risk function.
     The likelihood function of the observed data $z = (z_{1}, \dots, z_{N})$, denoted by $\elz$,
     is necessary to define the risk function and can be computed as
     $$\elz = \prod_{t=1}^N p(z_t;\theta). $$

     \begin{dfn}[Risk function]
       Let $\Pti$ be a family of positive densities on $\X$,
       $\Theta$ a parameter space of $\Pth$,
       $L$ a real function on $\Theta \times \Pti$ (a loss function),
       $z \in \X^{N}$ observed data 
       and $\Delta$ a family of predictive rules.
       The risk function $R : \Theta \times \Delta \to \R$ is defined as
       $$ R(\theta, \tau) = \sumz L(\theta, \tau(z)) \elz .$$
     \end{dfn}

     \begin{dfn}[Ordering]
       Let $\tau, \sigma$ be predictive rules.
       $\tau$ is said to be as good as $\sigma$, written $\tau \preceq \sigma$, if
       $$ R(\theta, \tau) \leq R(\theta, \sigma) \quad \textrm{for}\ \forall \theta \in \Theta .$$
       $\tau$ is said to be equivalent to $\sigma$, written $\tau \asymp \sigma$, if $\tau \preceq \sigma$ and $\sigma \preceq \tau$, namely,
       $$ R(\theta, \tau) = R(\theta, \sigma) \quad \textrm{for}\ \forall \theta \in \Theta .$$
       $\tau$ is said to be better than $\sigma$, written $\tau \prec \sigma$, if $\tau \preceq \sigma$ and $\sigma \not \preceq \tau$, namely,
       $$ R(\theta, \tau) \leq R(\theta, \sigma) \quad \textrm{for}\ \forall \theta \in \Theta \quad\textrm{and}\quad R(\theta, \tau) < R(\theta, \sigma) \quad \textrm{for}\ \exists \theta \in \Theta .$$
     \end{dfn}

     Let us introduce the admissible predictive rule\chg{,} which is an optimized element in the sense of the ordering.
     By using the concept of admissibility, we define two important properties of families of predictive rules.
     
     \begin{dfn}[Admissible]
       A predictive rule $\sigma$ is inadmissible\deltext{,} if there exists $\tau$ such that $\tau \prec \sigma$.
       Otherwise, that is\chg{,} $\tau \not \prec \sigma$ for each $\tau$, it is said to be admissible.
     \end{dfn}
     
     \begin{dfn}
       Let $T, S$ be families of predictive rules. $T$ is said to be complete \chg{in} $S$\deltext{,} if $T \subset S$ and
       $$ \forall \sigma \in S \setminus T.\ \exists \tau \in T\ \textrm{such that}\ \tau \prec \sigma .$$
       $T$ is said to be essentially complete \chg{in} $S$\deltext{,} if
       $$ \forall \sigma \in S.\ \exists \tau \in T\ \textrm{such that}\ \tau \preceq \sigma .$$
     \end{dfn}

     The following theorem shows that it is enough to search in the (essentially) complete family when we would like to find the admissible predictive rule.
     
     \begin{thm}
       If $T$ is complete and A is the set of all admissible rules, then $A \subset T$.
       If $T$ is essentially complete and there exists an admissible rule $\sigma \not \in T$,
       then there exists $\tau \in T$ which is equivalent to $\sigma$\chg{.}
     \end{thm}
     
     \begin{proof}
       The first half \chg{is proved} by contradiction. Assume $A \not \subset T$.
       Then there exists $\sigma \in A \setminus T$. Since $T$ is complete,
       there exists $\tau \in T$ such that $\tau \prec \sigma$.
       However, this means that $\sigma$ is inadmissible and conflicts with \chg{the} admissibility of $\sigma$.
       The second half \chg{is proved} as follows.
       Since $T$ is essentially complete, \deltext{then} there exists $\tau \in T$ such that $\tau \preceq \sigma$.
       Since $\sigma$ is admissible, \deltext{then} $\tau \not \prec \sigma$, namely, \chg{not both $\tau \preceq \sigma$ and $\sigma \not\preceq \tau$}.
       Hence, we have $\tau \preceq \sigma$ and $\sigma \preceq \tau$, therefore $\tau \asymp \sigma$.
     \end{proof}
\section{Bayesian Statistics}
\label{sec-4}

      In Bayesian statistics, it is assumed that the parameter of $\Pth$ has a distribution which is said to be a prior distribution.
      For the inference of the true density, we select a prior distribution instead of estimating the parameter. \\

      We first define a family of prior distributions and Bayesian predictive density.
      We second introduce the weak topology on a family of Borel probability measures, Prokhorov's theorem and its corollary.

      \begin{dfn}[Prior/Posterior Distribution]
        Let $\mathcal{B}(\Theta)$ be \chg{the} Borel algebra of $\Theta$
        and $\Pi$ \chg{the} family of probability \chg{measures} on $(\Theta,\mathcal{B}(\Theta))$.
        An element $\pi$ in $\Pi$ is said to be a prior distribution.
        Let $z \in \X^{N}$ be observed data.
        A posterior distribution $\piz$ is defined as follows\chg{:} 
        $$\piz (A) := \frac{1}{\Zpz} \int_{A} \elz \pi(\mathrm{d}\theta)\quad \textrm{for}\ A \in \mathcal{B}(\Theta) ,$$
        where $\Zpz := \intpr{\elz} > 0$ is a normalization factor.
      \end{dfn}
      
      \begin{dfn}[Bayes Risk]
        Let $\Delta$ be a family of predictive rules, $p_{\theta} \in \Pth$ and $q \in \Delta$.
        A risk function $R: \Theta \times \Delta \to \R$
        is an expectation of the loss function $D_{\alp}(\pt \Vert\ \cdot\ )$ by the observed data, that is,
        $$ \Rt{q} := \sumz \Dptq \elz. $$
        The Bayes risk $B : \Pi \times \Delta \to \R$
        is a marginalization of the risk function by the prior distribution, that is,
        $$ B_{\alp}(\pi,q) = \intpr{\Rt{q}} .$$
      \end{dfn}
      
      \begin{dfn}[Bayesian Predictive Density]
        Let $\pi \in \Pi$ be a prior distribution\chg{,} $z \in \X^{N}$ observed data and $\piz$ a posterior distribution. Then
        $$ \ppx := \left( \intps{\pxt^{\alp}} \right)^{\frac{1}{\alpha}}$$
        is an element \chg{of} $\Pti$. It is said to be \chg{the} Bayesian predictive density.
        The predictive rule $\tau : z \mapsto \ppx$ is said to be \chg{the} Bayes rule \chg{of $\pi$}.
      \end{dfn}
      
      \begin{thm}
        \chg{The} Bayes rule $\pp$ minimizes \chg{the} Bayes risk $B_{\alp}$, that is,
        $$ \forall \pi \in \Pi.\ \forall q \in \Delta.\ B_{\alp}(\pi,q) - B_{\alp}(\pi,\pp) \geq 0.$$
      \end{thm}
      
      \begin{proof}
        \begin{align*}
          B_{\alp}(\pi,q) - B_{\alp}(\pi,\pp) &= \intpr{\left( R_{\alp}(\theta,q) - R_{\alp}(\theta,\pp) \right)} \\
          &= \intpr{\sumz \left( D_{\alpha}(p_{\theta},q(z)) - D_{\alpha}(p_{\theta},\pp(z)) \right) \elz} \\
          &= \intps{\sumz \left( D_{\alpha}(p_{\theta},q(z)) - D_{\alpha}(p_{\theta},\pp(z)) \right)\ \Zpz } \\
          &= \sumz \intps{\left( D_{\alpha}(p_{\theta},q(z)) - D_{\alpha}(p_{\theta},\pp(z)) \right)\ \Zpz }.
        \end{align*}
        
        By Theorem 2.2 (cosine theorem),
        \begin{align*}
        \Dptq - &\Dptpp \\
        &= \Dppq - \frac{1}{\alp (1-\alp)} \sumx (\pwd{\pt} - \pwd{\pp})(\pwm{q} - \pwm{\pp}).
        \end{align*}
        
        By Definition 4.3 (Bayesian predictive density),
        $$ \intt{(\pwd{\pt} - \pwd{\pp})}{\chg{\piz}(\mathrm{d}\theta)} = \intt{\pwd{\pt}}{\chg{\piz}(\mathrm{d}\theta)} - \pwd{\pp} = 0. $$
        
        Since $q$ and $\pp$ \chg{do} not depend on $\theta$, we get
        $$\intps{ \left( \Dptq - \Dptpp \right) } = \Dppq .$$
        
        Therefore, we conclude that
        \[ B_{\alp}(\pi,q) - B_{\alp}(\pi,\pp) = \sumz \Zpz \Dppq \geq 0. \qedhere \]
      \end{proof}
      
      We would like to consider the properties of Bayesian statistical concepts using the weak topology on $\Pi$.
      We introduce some definitions and Prokhorov's theorem, then apply these to the family of prior distributions. \\
        
      Let $S$ be a separable complete metric space,
      $\mathcal{B}(S)$ Borel algebra on $S$,
      $\mathcal{M}$ a family of Borel \chg{probability} measures on $(S,\mathcal{B}(S))$ and
      $C_{b}(S)$ a family of bounded continuous real functions on $S$.
      
      \begin{dfn}[Weak Convergence]
        Let $\mu_n$ and $\mu$ be probability measures on $(S,\mathcal{B}(S))$.
        We say $\mu_n$ converges weakly to $\mu$\deltext{,} if
        $$ \lim_{n \to \infty} \int_{S} f(s) \mu_{n}(\mathrm{d} s) = \int_{S} f(s) \mu(\mathrm{d} s)\quad \textrm{for}\ \forall f \in C_{b}(S).$$
      \end{dfn}
      
      \begin{dfn}[Weak Topology]
        The base of the weak topology on the space $\mathcal{M}$ consists of the sets\deltext{.}
        $$ U_{f_1,\dots,f_n,\eps}(\mu) = \Biggl\{\ \nu \ \Biggm|\ \left| \int_{S} f_{i}(s) \mu(\mathrm{d}s) - \int_{S} f_{i}(s) \chg{\nu}(\mathrm{d} s) \right| < \eps, i = 1,\dots,n \ \Biggr\},$$
        where $\eps >0$, $\mu \in \mathcal{M}$ and $f_i \in C_{b}(\chg{S})$.
      \end{dfn}
      
      \begin{dfn}[Tightness]
        $\mathcal{M}$ is said to be tight\deltext{,}
        if for every $\eps>0$, there exists a compact set $K_{\eps}$
        such that $\mu(\chg{S} \setminus K_{\eps}) < \eps$
        for all $\mu \in \mathcal{M}$.
      \end{dfn}
      
      \begin{thm}[Prokhorov's Theorem]
        If $\mathcal{M}$ is tight, then $\mathcal{M}$ is relatively \deltext{and} sequentially compact in the weak topology,
        that is, each sequence $\{\mu_n\} \subset \mathcal{M}$ contains some subsequence
        converging weakly to some Borel measure on $(S,\mathcal{B}(S))$.
      \end{thm}
      
      \begin{proof}
        See \cite{billingsley1971weak}, \chg{pp.}~9--12.
      \end{proof}
  
      \begin{cor}
        Let $\Theta$ be a compact subset of $S$ and
        $\Pi$ the family of all Borel \chg{probability} measures \chg{on} $(\Theta,\mathcal{B}(\Theta))$.
        Then, $\Pi$ is compact in the weak topology.
      \end{cor}
      
      \begin{proof}
        $\Pi$ is tight since we can take $K_{\eps}=\Theta$ for every $\eps>0$.
        Then $\Pi$ is relatively \deltext{and} sequentially compact. The limit is in $\Pi$
        and, in fact, \chg{$\Pi$} is metrizable. Therefore, \chg{$\Pi$} is compact.
     \end{proof}
\section{Main Result}
\label{sec-5}

    We prove that the family of Bayes rules is essentially complete \chg{in} the family of predictive rules under the risk function $R_{\alp}$\deltext{.}
    when $\alp \in (0,1)$. For the case of $\alp=1$, the similar result is proved by F. Komaki \cite{komaki2011bayesian}.
    We mainly follow his approach\chg{;} however\chg{,} the course of the proof is somewhat different from his \deltext{one}.
    \begin{thm}
      Suppose $\alp \in (0,1)$. Let $\Delta$ be a family of predictive rules and $\Delta_{\Pi}$ a family of Bayes rules,
      $\Theta$ a compact parameter space of $\Pth$ and $R_{\alp}$ the risk function. \chg{Then}
      $$\forall q \in \Delta.\ \exists\ r \in \Delta_{\Pi} \ \textrm{such that}\ \forall \theta \in \Theta.\ \Rt{r} \leq \Rt{q}$$
    \end{thm}
    
    This is \deltext{the} our main result. We shall give the sketch of the proof.
    We take notice of \chg{the} difference of Bayes risks
    $\Jp := \B{\pi}{q} - \B{\pi}{\pp}$\chg{,} which appeared in the proof of Theorem 4.4. \\

    Let $\pis$ be a minimum point of $\Jp : \Pi \to \R$ (cf. Lemma 6.1)
    and $\pit$ be a Dirac measure with fixed $\varphi \in \Theta$.
    The line segment between $\pis$ and $\pit$ plays an important role in the proof.
    Let $\lam \in [0,1]$, $\pie := \intdiv{\pit}{\pis}$ and $p \in \Delta$. Since
    \begin{align*}
      \B{\pie}{p} &= \intt{\Rt{p}} \pie(\dit) \\
      &= \intt{\Rt{p}} \bigl\{\intdiv{\pit(\dit)}{\pis(\dit)}\bigr\} \\
      &= \intdiv{\Rp{p}}{\B{\pis}{p}},
    \end{align*} 
    we have
    \begin{align*}
      \Jpe &= \B{\pie}{q} - \B{\pie}{\ppe} \\
      &= \intdiv{(\Rp{q}- \Rp{\ppe})}{(\B{\pis}{q} - \B{\pis}{\ppe})}.
    \end{align*} 
    Since $\pis$ is a minimum point of $\Jp$, that is, $\Jpe \geq \Jps$,
    \begin{align*}
      &\intdiv{(\Rp{q}- \Rp{\ppe})}{(\B{\pis}{q} - \B{\pis}{\ppe})} \\
      &\qquad\qquad\qquad\qquad\qquad\qquad\qquad\qquad \geq \B{\pis}{q} - \B{\pis}{\chg{\pps}}, \\
      \intertext{and}
      &\lam(\Rp{q}- \Rp{\ppe}) \geq \lam(\B{\pis}{q} - \B{\pis}{\pps}) \\
      &\qquad\qquad\qquad\qquad\qquad\qquad\qquad\qquad + (1-\lam) (\B{\pis}{\ppe} - \B{\pis}{\pps}).
    \end{align*}
    Let $\lam>0$. Then we get
    $$ \Rp{q}- \Rp{\ppe} \geq (\B{\pis}{q} - \B{\pis}{\pps}) + (1-\lam) \frac{\B{\pis}{\ppe} - \B{\pis}{\pps}}{\lam} .$$
    The first term of the right-hand side is nonnegative since $\pps$ is \chg{the} Bayes rule \chg{of $\pis$} (cf. Theorem 4.4).
    In fact, the second term goes to $0$ as $\lam \downarrow 0$ (cf. Lemma 6.3). Therefore, the left-hand side is nonnegative\chg{ in the limit $\lam \downarrow 0$, which equals $\Rp{q}-\Rp{\pps}$ by the continuity of $\ppe$ in $\lam$ shown in the proof of Lemma 6.2}.
    This leads \chg{to} the conclusion of the theorem.
    
\section{Proof}
\label{sec-6}

    The main theorem can be reduced to three lemmas.
    In this section, we give these statements and proofs.
    
    \begin{lem}
      Let $\Pi$ be a family of prior distributions, $B_{\alp}$ a Bayes risk
      and $\pp$ a Bayes rule. With $q \in \Delta$ fixed,
      $\Jp :=\B{\pi}{q} - \B{\pi}{\pp}$ has a minimum point $\pis$ in $\Pi$.
    \end{lem}
    
    \begin{proof}
      $\Pi$ is \deltext{a} compact in the weak topology.
      Hence, it is enough to show that $\Jp$ is continuous.
      We first show that $\Zp$ is continuous, second $\Dppq$. Since $\elz \in \Cbt$ and by the definition of the weak topology,
      $$ \Zpz = \intpr{\elz} $$
      is continuous. We can show that $\Dppq$ is continuous in \chg{a} similar way.
      Since $\pwd{\pxt} \in \Cbt$,
      $$ \pwd{\ppx} = \intps{\pwd{\pxt}} $$
      is continuous, and the mapping $x \mapsto x^{1/\alp}$ is continuous, then
      $$ \ppx = \bigl\{ \pwd{\ppx} \bigr\}^{1/\alp} $$
      is also continuous. Therefore
      $$ \Dppq = \chg{\frac{1}{\alp(1-\alp)}} \sumx \biggl\{ \alp \pp(x) + (1-\alp) q(x) - \pwd{\pp(x)} \pwm{q(x)} \biggr\} $$
      is continuous. As a result\chg{,}
      $$\Jp = \sumz \Zpz \Dppq$$
      is continuous on $\Pi$.
    \end{proof}
    
    \begin{lem}
      Let $\lam \in [0,1]$, $\pie := \intdiv{\pit}{\pis}$ \ and\ $I(\lam) := \B{\pis}{\ppe}$.
      Then, $I(\lam)$ is continuous on [0,1], differentiable on (0,1) and
      \begin{chgblock}
      $$I'(\lam) = \frac{1}{\alp^{2}} \sumz \frac{\Zpt \Zps^{2}}{\Zpe^{2}} \sumx \ppe(x)^{1-2\alp}(\pwd{\ppe(x)} - \pwd{\pps(x)})(\pwd{\ppt(x)} - \pwd{\pps(x)}).$$
      \end{chgblock}
    \end{lem}
    
    \begin{proof}
      \begin{align*}
        I(\lam) = B_{\alp}(\pis,\ppe) &= \intt{\Rt{\ppe}}{\pis (\dit)} \\
        &= \intt{\sumz \Dptppe \elz}{\pis (\dit)} \\
        &= \intt{\sumz \Dptppe \Zpsz}{\pisz (\dit)} \\
        &= \sumz \Zpsz \intt{\Dptppe}{\pisz (\dit)}
      \end{align*}
      and
      \begin{align*}
        \intt{&D_{\alpha}(\pt \Vert \chg{\ppe}(z))}{\pisz (\dit)} \\
        &= \frac{1}{\alp(1-\alp)} \intt{\sumx (\alp \pt + (1-\alp) \ppe - \pwd{\pt}\pwm{\ppe})}{\pisz (\dit)} \\
        &= \frac{1}{\alp(1-\alp)} \sumx \Biggl\{ \alp\ \biggl(\intt{\pt}{\pisz (\dit)}\biggr) + (1-\alp) \ppe - \biggl(\intt{\pwd{\pt}}{\pisz (\dit)}\biggr)\ \pwm{\ppe} \Biggr\}\\
        &= \frac{1}{\alp(1-\alp)} \sumx \Biggl\{ \alp\ \biggl(\intt{\pt}{\pisz (\dit)}\biggr) + (1-\alp) \ppe - \pwd{\pps}\pwm{\ppe} \Biggr\} .
      \end{align*}
      It is enough for showing the continuity of $I(\lam)$ to show that $\ppe : \lam \mapsto \ppe(x;z)$ is continuous on [0,1].
      To do that, we need the posterior distribution $\piez$.
      Setting $A \in \mathcal{B}(\Theta)$, we have
      \begin{align*}
        \piez(A) &= \frac{1}{\Zpe} \int_{A} \elz \pie (\dit) \\
        &= \frac{1}{\Zpe} \int_{A} \elz \bigl\{\intdiv{\pit(\dit)}{\pis(\dit)} \bigr\} \\
        &= \frac{1}{\Zpe} \biggl\{ \intdiv{\int_{A} \elz \pit (\dit)}{\int_{A} \elz \pis (\dit)} \biggr\} \\
        &= \frac{1}{\Zpe} \biggl\{ \intdiv{\Zpt \pitz (A)}{\Zps \pisz (A)} \biggr\} \\
        &= \intdiv{\frac{\Zpt}{\Zpe}\pitz (A)}{\frac{\Zps}{\Zpe} \pisz (A)}.
      \end{align*}
      Now we can compute $\ppex$ as follows.
      \begin{align*}
        {\ppex}^{\chg{\alpha}} &= \intt{{\pxt}^{\chg{\alpha}}} {\piez}(\dit) \\
        &= \intt{{\pxt}^{\chg{\alpha}}} \left\{ \intdiv{\frac{\Zpt}{\Zpe} \pitz (\dit)}{\frac{\Zps}{\Zpe} \pisz (\dit)} \right\} \\
        &= \intdiv{\frac{\Zpt}{\Zpe} \intt{{\pxt}^{\chg{\alpha}}} \pitz (\dit)}{\frac{\Zps}{\Zpe} \intt{{\pxt}^{\chg{\alpha}}} \pisz (\dit)} \\
        &= \intdiv{\frac{\Zpt}{\Zpe} {\ppt (x;z)}^{\chg{\alpha}}}{\frac{\Zps}{\Zpe} {\pps (x;z)}^{\chg{\alpha}}}.
      \end{align*}
      Since $\Zpe$ \chg{becomes a} one variable affine function:
      \begin{align*}
        \Zpe &= \intpe \elz \\
        &= \intt{\elz}{\bigl\{ \intdiv{\pit(\dit)}{\pis(\dit)} \bigr\}} \\
        &= \intdiv{\intt{\elz}{\pit(\dit)}}{\intt{\elz}{\pis(\dit)}} \\
        &= \intdiv{\Zpt}{\Zps}.
      \end{align*}  
      Then $\Zpe$ is continuous on $[0,1]$ and takes nonzero \chg{values} at $\lam=0,1$\chg{, hence on $[0,1]$}.
      This implies that $1/\Zpe$ is also continuous on $[0,1]$.
      Since a mapping $x \mapsto x^{\chg{1/\alp}}$ is continuous,
      we conclude that $\ppe(x;z)$ is continuous on $[0,1]$. \\

      Let us show that $I(\lam)$ is differentiable on (0,1).
      Since $\Zpe = \intdiv{\Zpt}{\Zps}$, 
      $$ \dide \Zpe = \Zpt - \Zps. $$
      The case of $\ppe : \lam \mapsto \ppe(x;z)$ is immediately obtained. Because
      $1/\Zpe$ is also differentiable on $(0,1)$, so is $\ppe^{\chg{\alpha}}$.
      Then, we have
      $$ \dide \ppe = \frac{1}{\chg{\alp}}\ \ppe^{\chg{1-\alpha}} \dide \ppe^{\chg{\alpha}} .$$
      \chg{Here},
      \begin{align*}
      & \dide \left( \lam \frac{1}{\Zpe} \right) = \frac{\Zpe - \lam (\Zpt - \Zps)}{\Zpe^2} = \frac{\Zps}{\Zpe^2}, \\
      & \dide \left\{ (1-\lam) \frac{1}{\Zpe} \right\} = \frac{- \Zpe - (1-\lam) (\Zpt - \Zps)}{\Zpe^2} = - \frac{\Zpt}{\Zpe^2}.
      \end{align*}
      We get
      \begin{align*}
        \dide \ppe^{\chg{\alpha}} &= \dide \left( \lam \frac{1}{\Zpe} \right) \Zpt \ppt^{\chg{\alpha}}
        + \dide \left\{ (1-\lam) \frac{1}{\Zpe} \right\} \Zps \pps^{\chg{\alpha}} \\
        &= \left( \frac{\Zps}{\Zpe^2} \right) \Zpt \ppt^{\chg{\alpha}} - \left( \frac{\Zpt}{\Zpe^2} \right) \Zps \pps^{\chg{\alpha}} \\
        &= \frac{\Zpt \Zps}{\Zpe^2} (\ppt^{\chg{\alpha}} - \pps^{\chg{\alpha}}).
      \end{align*}  
      Therefore,
      \begin{align*}
        \dide \intt{D_{\alpha}(\pt \Vert \chg{\ppe}(z))}{\pisz (\dit)} &= \frac{1}{\alp(1-\alp)} \sumx \biggl\{ (1-\alp) \left( \dide \ppe \right) - \pwd{\pps} \left( \dide \pwm{\ppe} \right) \biggr\} \\
        &= \chg{\frac{1}{\alp(1-\alp)} \sumx (1-\alp)\bigl(1-\pwd{\pps}\,\ppe^{-\alp}\bigr)\left( \dide \ppe \right)} \\
        &= \chg{\frac{1}{\alp^{2}} \sumx \ppe^{1-2\alp}(\pwd{\ppe} - \pwd{\pps}) \left( \dide \pwd{\ppe} \right)} \\
        &= \chg{\frac{1}{\alp^{2}} \frac{\Zpt \Zps}{\Zpe^2} \sumx \ppe^{1-2\alp}(\pwd{\ppe} - \pwd{\pps}) (\pwd{\ppt} - \pwd{\pps})}.
      \end{align*}
      Thus, \chg{multiplying by $\Zpsz$ and summing over $z$,} we have
      \[ \chg{I'(\lam) = \frac{1}{\alp^{2}} \sumz \frac{\Zpt \Zps^{2}}{\Zpe^{2}} \sumx \ppe(x)^{1-2\alp}(\pwd{\ppe(x)} - \pwd{\pps(x)})(\pwd{\ppt(x)} - \pwd{\pps(x)})}. \qedhere \]
      
    \end{proof}
    
    \begin{lem}
    There exists the right-hand limit of $I'(\lam)$, written $I'(0)$.
    It is zero and is equal to the right-hand derivative of $I(\lam)$ at $\lam=0$, that is,
    $$ \lim_{\lam \downarrow 0} \frac{\B{\pis}{\ppe} - \B{\pis}{\pps}}{\lam} = I'(0) = 0.$$  
    \end{lem}
    
    \begin{proof}
      Since $1/\Zpe$ and $\pwd{\ppe}$ are continuous on [0,1],
      \deltext{then} there exists a right-hand limit of $I'(\lam)$ at $\lam=0$.
      Let
      $$ I'(0) = \lim_{\lam \downarrow 0} I'(\lam). $$
      Since $\pwd{\ppe} \to \pwd{\pps}$ as $\lam \to 0$, \deltext{then} $I'(0) = 0$.
      Setting $\lam' \in (0,1)$, by the mean value theorem, there exists a point $c$ in $(0,\lam')$ such that
      $$ I'(c) = \frac{I(\lam')-I(0)}{\lam'}. $$
      Therefore,
      $$ \lim_{\lam' \downarrow 0} \frac{I(\lam')-I(0)}{\lam'} = I'(0) =  0. $$
      Now Theorem 5.1 is proved.
    \end{proof}
\begin{chgblock}
\section{Discussion}

\subsection{Relation to the general theory}
The main theorem is a consequence of known results. Bayes rules form an essentially complete class for a compact parameter space and continuous risk functions by the complete class theorems of Wald \cite{Wal50}, Le Cam \cite{LeC55} and Berger \cite[\S8.8, Theorem~12]{Ber85}, once the actions are truncated to a compact set, which is possible here because $D_{\alp}(p\Vert q)$ increases in $q(x)$ beyond $p(x)$. For the Kullback--Leibler loss the statement, with the same functional, is Theorem~1 of Komaki \cite{komaki2011bayesian}. Moreover, $D_{\alp}$ is a Bregman divergence in the coordinates $p^{\alp}$ \cite{Ama09}, the cosine theorem (Theorem~2.2) is its three-point identity, and the argument of Section~5 is the Pythagorean inequality for a Bregman projection onto the convex hull of the model, suitably lifted, cf.\ \cite{Csi75,GD04,Pre09}.

\subsection{What the explicit construction adds}
The general theorems assert that a dominating Bayes rule exists. The argument of Section~5 identifies it and measures the improvement.

\begin{prop}\label{prop:uniform}
Let $q\in\Delta$, let $\pis$ be any minimizer of $\Jp$, and put $J^*:=\Jps=\sumz\Zpsz\Dppsq$. Then for every $\varphi\in\Theta$
$$ \Rp{q}-\Rp{\pps}\ \geq\ J^*, $$
with equality for $\pis$-almost every $\varphi$, and $J^*=0$ if and only if $q=\pps$.
\end{prop}
\begin{proof}
In the last inequality of Section~5 the first term on the right is $J^*$ and the second is nonnegative by Theorem~4.4, so $\Rp{q}-\Rp{\ppe}\geq J^*$, and $\lam\downarrow0$ gives the inequality. Integrating it against $\pis$ gives $\B{\pis}{q}-\B{\pis}{\pps}\geq J^*$, which is an equality, so the nonnegative function $\Rp{q}-\Rp{\pps}-J^*$ vanishes $\pis$-almost everywhere. Finally $\Zps>0$ and $D_{\alp}(p\Vert q)=0$ only for $p=q$.
\end{proof}

Thus every predictive rule that is not a Bayes rule is strictly dominated by a Bayes rule, uniformly by $J^*>0$, and the admissible rules are exactly the Bayes rules, since $\pp$ is the unique minimizer of $B_{\alp}(\pi,\cdot\,)$ by Theorem~4.4. Since $\Jp=\B{\pi}{q}-\min_r\B{\pi}{r}$ is convex in $\pi$, the dominating rule and the gain $J^*$ are found by a convex program over priors.

\end{chgblock}

\providecommand{\bysame}{\leavevmode\hbox to3em{\hrulefill}\thinspace}
\providecommand{\MR}{\relax\ifhmode\unskip\space\fi MR }
\providecommand{\MRhref}[2]{%
  \href{http://www.ams.org/mathscinet-getitem?mr=#1}{#2}
}
\providecommand{\href}[2]{#2}


\begin{thebibliography}{10}

\bibitem{amari2007methods}
S.~Amari and H.~Nagaoka, \emph{Methods of information geometry}, American
  Mathematical Society, 2007.

\bibitem{billingsley1971weak}
P.~Billingsley, \emph{Weak convergence of measures}, SIAM, 1971.

\bibitem{ferguson1967mathematical}
T.S. Ferguson, \emph{Mathematical statistics: A decision theoretic approach},
  Academic Press New York, 1967.

\bibitem{komaki2011bayesian}
F.~Komaki, \emph{Bayesian predictive densities based on latent information
  priors}, Journal of Statistical Planning and Inference \textbf{141} (2011),
  no.~12, 3705--3715.

\bibitem{zhu1998information}
H.~Zhu, R.~Rohwer, et~al., \emph{Information geometry, bayesian inference,
  ideal estimates and error decomposition}, Santa Fe Inst. Tech. Rep
  \textbf{98} (1998), 06--45.

\begin{chgblock}
\bibitem{ZR95} H.~Zhu and R.~Rohwer, \emph{Information geometric measurements of generalisation}, Technical Report NCRG/4350, Aston University, 1995.
\bibitem{Wal50} A.~Wald, \emph{Statistical decision functions}, Wiley, 1950.
\bibitem{LeC55} L.~Le Cam, \emph{An extension of Wald's theory of statistical decision functions}, Annals of Mathematical Statistics \textbf{26} (1955), 69--81.
\bibitem{Ber85} J.~O. Berger, \emph{Statistical decision theory and Bayesian analysis}, 2nd ed., Springer, 1985.
\bibitem{Csi75} I.~Csisz\'ar, \emph{$I$-divergence geometry of probability distributions and minimization problems}, Annals of Probability \textbf{3} (1975), 146--158.
\bibitem{GD04} P.~D. Gr\"unwald and A.~P. Dawid, \emph{Game theory, maximum entropy, minimum discrepancy and robust Bayesian decision theory}, Annals of Statistics \textbf{32} (2004), 1367--1433.
\bibitem{Pre09} J.~B. Predd, R.~Seiringer, E.~H. Lieb, D.~N. Osherson, H.~V. Poor, and S.~R. Kulkarni, \emph{Probabilistic coherence and proper scoring rules}, IEEE Transactions on Information Theory \textbf{55} (2009), 4786--4792.
\bibitem{Ama09} S.~Amari, \emph{$\alpha$-divergence is unique, belonging to both $f$-divergence and Bregman divergence classes}, IEEE Transactions on Information Theory \textbf{55} (2009), 4925--4931.
\bibitem{CA10} A.~Cichocki and S.~Amari, \emph{Families of alpha- beta- and gamma-divergences: flexible and robust measures of similarities}, Entropy \textbf{12} (2010), 1532--1568.
\end{chgblock}
\end{thebibliography}
\end{document}